\documentclass[a4paper]{amsart}
\usepackage[T1]{fontenc}
\usepackage[utf8]{inputenc}
\usepackage{lmodern,amssymb}
\usepackage[expansion=false]{microtype}
\usepackage[hidelinks]{hyperref}
\usepackage{bookmark}

\hypersetup{
  pdflang={en-US},
  pdfauthor={Diego Jauré},
  pdfkeywords={Rigid symmetry, group algebra, FC-hypercentral group, convolution, spectral radius},
  pdftitle={Every Symmetric Discrete Group Is Rigidly Symmetric},
  pdfsubject={Rigid symmetry and uniform inversion for discrete groups of arbitrary cardinality}
}
\newtheorem{major}{Theorem}

\newtheorem{theorem}{Theorem}[section]
\newtheorem{lemma}[theorem]{Lemma}
\newtheorem{proposition}[theorem]{Proposition}
\newtheorem{corollary}[theorem]{Corollary}
\numberwithin{equation}{section}

\newcommand{\C}{\mathbb C}
\newcommand{\R}{\mathbb R}
\newcommand{\one}{\mathbf 1}
\newcommand{\BH}{\mathcal B(H)}
\newcommand{\F}{\mathcal F}
\newcommand{\X}{\mathcal X}
\newcommand{\Y}{\mathcal Y}
\newcommand{\norm}[1]{\lVert#1\rVert}
\newcommand{\rad}{\operatorname{r}}
\newcommand{\op}{\mathrm{op}}
\newcommand{\fin}{\Subset}
\DeclareMathOperator{\FC}{FC}
\DeclareMathOperator{\supp}{supp}
\allowdisplaybreaks[1]

\begin{document}

\title[Every Symmetric Discrete Group Is Rigidly Symmetric]%
{Every Symmetric Discrete Group\\ Is Rigidly Symmetric}
\author{Diego Jauré}

\begin{abstract}
We prove that every symmetric discrete group is rigidly symmetric,
without any restriction on cardinality. We first prove rigid symmetry
for discrete FC-hypercentral groups $G$. For each nonnegative
$h\in\ell^1(G)$, the inverses $(1+F^*F)^{-1}$ have a common summable
envelope as $F$ ranges over matrix-valued functions of arbitrary size
with $\norm{F(g)}\le h(g)$. The key is an equality of exponential
growth rates for mixed convolution products, measured by their common
envelope and in the regular representation. To deduce FC-hypercentrality
from scalar symmetry, we use Omland's theorem that a discrete ICC
group with symmetric group algebra is trivial.
\end{abstract}

\maketitle
\section{Introduction}\label{sec:intro}

In 1932, Wiener \cite{W} proved that if a function on the circle never vanishes
and has an absolutely convergent Fourier series, so does its
reciprocal. Equivalently, the Fourier transform identifies
$\ell^1(\mathbb Z)$ with an inverse-closed subalgebra of $C(\mathbb T)$.
In particular, the spectrum of $a^*a$ in $\ell^1(\mathbb Z)$ is the
range of $|\widehat a|^2$.

Recall that a Banach $*$-algebra $A$ is \emph{symmetric} if
$\sigma_A(x^*x)\subseteq[0,\infty)$ for every $x\in A$, with spectra
taken in the unitization when necessary. A discrete group $G$ is
\emph{symmetric} if $\ell^1(G)$ is symmetric, and \emph{rigidly symmetric}
if $\ell^1(G,D)\cong\ell^1(G)\widehat\otimes_\pi D$ is symmetric for
every C$^*$-algebra $D$.

In 1979, Leptin and Poguntke \cite[p.~131]{LP} introduced rigid
symmetry. They proved that it passes to central extensions of discrete
groups \cite[Theorem~7, pp.~132--133]{LP}. In their proof, operator
coefficients absorb the twist induced on the quotient by a character
of the central subgroup. Induction then gives rigid symmetry for all
discrete nilpotent groups.

They also asked whether every symmetric Banach $*$-algebra is rigidly
symmetric. Lee, Samei and Wiersma \cite{LSW} gave a negative answer in
2024 by showing that a C$^*$-algebra is rigidly symmetric precisely
when it is of type~I.

For group algebras, taking $D=\C$ shows that every rigidly symmetric
group is symmetric. In 2008, Fendler, Gröchenig and Leinert
\cite[p.~503]{FGL} raised the converse question in their study of
convolution-dominated operators.
\begin{center}
\emph{Is every symmetric discrete group rigidly symmetric?}
\end{center}
For an amenable, rigidly symmetric discrete group $G$, they proved
that the algebra of convolution-dominated operators is inverse-closed
in $\mathcal B(\ell^2(G))$ \cite[Theorem~2 and Corollary~3]{FGL}.
Theorem~\ref{thm:A} answers their question affirmatively and allows
rigid symmetry to be replaced by symmetry in this result.

The same question arises in the study of twisted crossed products
\cite{M}, graded C$^*$-algebras \cite{JM} and Fell bundles
\cite[\S1.2, p.~30]{FJM}.

\pagebreak[3]
Our motivation comes from a noncommutative version of Wiener's theorem.
Let $B$ be a unital C$^*$-algebra topologically graded by $G$.
If $x=\sum_g x_g$ is invertible in $B$, with $x_g\in B_g$ and
$\sum_g\norm{x_g}<\infty$, must $x^{-1}$ admit such an expansion?
Jauré and Măntoiu \cite{JM} proved that it does if $G$ is rigidly
symmetric. This hypothesis also ensures symmetry of the algebra of
summable sections of every Fell bundle over $G$ \cite[Theorem~2.3(i)]{FJM}.
By Theorem~\ref{thm:A}, symmetry of $\ell^1(G)$ alone suffices for
both conclusions, even when $G$ is uncountable.

Throughout, $G$ is an arbitrary discrete group with identity $e$.
Our approach begins with a result that predates the introduction of
rigid symmetry. In 1974, Leptin \cite[Theorem~1]{L} proved that
matrices over a symmetric Banach $*$-algebra form a symmetric algebra.
Write $A_n=\ell^1(G,M_n(\C))$, with the operator norm on the
coefficients. For fixed $n$, this algebra and $M_n(\ell^1(G))$ are
$*$-isomorphic with equivalent norms. Thus if $\ell^1(G)$ is symmetric,
the inverse $V_F=(1+F^*F)^{-1}$ exists in $A_n$ for every $F\in A_n$.
The issue is to control the coefficients of these inverses as $n$ varies.

For $h\in\ell^1(G)_+$, where positivity is pointwise, set
\begin{equation}\label{eq:family}
 \F_{h,n}=\{F\in A_n:\norm{F(g)}_{\op}\le h(g)\text{ for every }g\in G\}.
\end{equation}
Whenever all the inverses $V_F$ in these families exist, we put
\begin{equation}\label{eq:CG}
 C_G(h)=\sup_{n,F}\norm{V_F}_1,\qquad
 k_h(g)=\sup_{n,F}\norm{V_F(g)}_{\op}.
\end{equation}
Here $\sup_{n,F}$ ranges over $n\ge1$ and $F\in\F_{h,n}$.

\begin{major}\label{thm:A}
Let $G$ be a discrete group of arbitrary cardinality with symmetric
group algebra $\ell^1(G)$. Then $G$ is rigidly symmetric and, for
every $h\in\ell^1(G)_+$,
\[
 C_G(h)=\sum_{g\in G} k_h(g)<\infty .
\]
\end{major}

We deduce Theorem~\ref{thm:A} from Theorem~\ref{thm:C} using Omland's
theorem that a discrete ICC group with symmetric group algebra is
trivial \cite[Theorem~1.1]{O}. This is the only result we use from
his preliminary preprint. The proofs of Theorems~\ref{thm:B}
and~\ref{thm:C} are independent of that preprint.

Different matrix sizes may be needed to approximate the suprema
at different points of $G$. Finite direct sums in \eqref{eq:family}
let us approximate them simultaneously on any finite set. This gives
the equality in Theorem~\ref{thm:A}. To prove finiteness and rigid
symmetry, we first establish the following criterion.

\begin{theorem}[Envelope criterion]\label{thm:main}
Let $G$ be a discrete group such that $\ell^1(G)$ is symmetric,
and let $H$ be a separable infinite-dimensional Hilbert space.
The following conditions are equivalent.
\begin{enumerate}
\item[\textup{(i)}] $G$ is rigidly symmetric.
\item[\textup{(ii)}] $\ell^1(G,\BH)$ is symmetric.
\item[\textup{(iii)}] $C_G(h)<\infty$ for every $h\in\ell^1(G)_+$.
\item[\textup{(iv)}] $k_h\in\ell^1(G)$ for every $h\in\ell^1(G)_+$.
\end{enumerate}
For each $h$ we have the identities in $[0,\infty]$
\begin{equation}
 C_G(h)=\sum_{g\in G}k_h(g)=\sup_{S\fin G}C_G(h\one_S),
 \label{eq:exhaust}
\end{equation}
where $S\fin G$ means that $S$ is a finite subset of $G$.
\end{theorem}

For discrete FC-hypercentral groups, we use the growth formula for
mixed products in Theorem~\ref{thm:B} to construct the inverses $V_F$
and prove rigid symmetry (Theorem~\ref{thm:C}). In particular, we
obtain an independent proof that every such group is hermitian,
a result sketched in \cite[Theorem~5.1]{O}.

\section{The envelope criterion}\label{sec:env}

A sum of nonnegative terms denotes the supremum of its finite subsums.
Limits over finite subsets are taken with respect to inclusion.

Every $X\in\ell^1(G,E)$, for any Banach space $E$, has at most countable
support, since $\{g:\norm{X(g)}\ge 1/j\}$ is finite for each $j\ge1$.

Our conventions for convolution, involution and norm are
\[
 (FX)(g)=\sum_s F(s)X(s^{-1}g),\quad F^*(g)=F(g^{-1})^*,\quad
 \norm F_1=\sum_g\norm{F(g)}.
\]
When the coefficient algebra is unital, the identity is $1=\delta_e I$. Absolute convergence
gives $\norm{FX}_1\le\norm F_1\norm X_1$. For coefficients in
$\mathcal B(K)$, we write
\[
 \Lambda(F)=\sum_g\lambda_g\otimes F(g)
       \quad\text{on }\ell^2(G)\otimes K,\qquad J_s\xi=\delta_s\otimes\xi,
\]
where $\lambda$ is the left regular representation of $G$. The series
converges in norm and defines a contractive $*$-representation. It is
faithful, since
\begin{equation}
 J_r^*\Lambda(F)J_s=F(rs^{-1}),\qquad \norm{F(g)}\le\norm{\Lambda(F)} .
 \label{eq:extraction}
\end{equation}
When $K=\C^n$, we also write $\Lambda_n$. Whenever $V_F$ exists,
$\Lambda_n(V_F)=(I+\Lambda_n(F)^*\Lambda_n(F))^{-1}$ is a positive
contraction. Thus $k_h\le1$ whenever it is defined, and $F=0$ gives
$k_h(e)=1$.

\begin{lemma}[Coordinatewise suprema]\label{lem:blocks}
Suppose that for every $n$ we assign to each $F\in\F_{h,n}$ an element
$P(F)\in A_n$ in a way that respects finite direct sums. Then
\begin{equation}
 \sup_{n,F}\norm{P(F)}_1=\sum_g\sup_{n,F}\norm{P(F)(g)} .
 \label{eq:blocks}
\end{equation}
Here and below, abbreviated suprema range over the indicated families.
\end{lemma}
\begin{proof}
The right-hand side bounds the left-hand side. If any coordinatewise
supremum is infinite, both sides are infinite. Otherwise, fix a nonempty
finite set $T$ and choose, for each $g\in T$, a function $F_g$ such that
$\norm{P(F_g)(g)}$ is within $\varepsilon/|T|$ of the supremum.
The direct sum $F=\bigoplus_{g\in T}F_g$ is still dominated by $h$, and
$\norm{P(F)(s)}=\max_{g\in T}\norm{P(F_g)(s)}$. Summing over $s\in T$,
letting $\varepsilon$ tend to zero and taking the supremum over
finite $T\subseteq G$ gives the reverse inequality.
\end{proof}

\begin{lemma}\label{lem:invert}
A unital Banach $*$-algebra $A$ is symmetric if and only if $1+x^*x$
is invertible in $A$ for every $x\in A$.
\end{lemma}
\begin{proof}
Necessity is immediate. Conversely, for $a=a^*$ and $s,t\in\R$ with
$t\ne0$, the commuting factors in $(a-s-it)(a-s+it)=(a-s)^2+t^2$
have invertible product by the hypothesis applied to $(a-s)/t$.
Hence $a$ has real spectrum. For $a=x^*x$, the same hypothesis applied
to $x/\sqrt{\alpha}$ excludes $-\alpha$ for every $\alpha>0$.
\end{proof}

\begin{proof}[Proof of Theorem~\ref{thm:main}]
Apply Lemma~\ref{lem:blocks} to $P(F)=V_F$, which respects direct sums
by uniqueness of the inverse. This proves the first equality in
\eqref{eq:exhaust} and the equivalence of (iii) and (iv). For fixed $F$
and $n$, the net $(F\one_S)_{S\fin G}$ converges to $F$ in $A_n$.
Hence $V_{F\one_S}\to V_F$ by continuity of inversion. This proves the second equality and also gives
$k_h(g)=\sup_{S\fin G}k_{h\one_S}(g)$.

The implication (i)$\Rightarrow$(ii) is immediate. To prove
(ii)$\Rightarrow$(iii), suppose (iii) fails. Choose $F_j\in\F_{h,n_j}$ for a single $h$ such that
$\norm{V_{F_j}}_1\to\infty$. On $\bigoplus_j\C^{n_j}\simeq H$, the
function $X(g)=\bigoplus_j F_j(g)$ satisfies $\norm{X(g)}\le h(g)$.
Under (ii), $1+X^*X$ has an inverse in $\ell^1(G,\BH)$. This inverse
commutes with the block projections, viewed as elements supported at $e$,
and its compression to the $j$th block is $V_{F_j}$. The $\ell^1$-norm of each compression is bounded by
that of the inverse, a contradiction.

Assume (iv) and take $X\in\ell^1(G,\BH)$ with $h(g)=\norm{X(g)}$.
Let $P_n\uparrow I$ be orthogonal projections of rank $n$, and put
$F_n(g)=P_nX(g)|_{P_nH}$. Extend $V_{F_n}$ by zero on the orthogonal
complement and set
\[
 W_n(g)=V_{F_n}(g)+\delta_{g,e}(I-P_n).
\]
Then $\norm{W_n(g)}\le k_h(g)$, including at $e$. If
$T=\Lambda(X)$, $R_n=I\otimes P_n$, and $T_n=R_nTR_n$, then
$\Lambda(W_n)=(I+T_n^*T_n)^{-1}$. Since $R_n$ converges to the
identity on elementary tensors and $\norm{R_n}=1$, it converges
strongly to the identity on $\ell^2(G)\otimes H$. Thus $T_n$ and $T_n^*$ are uniformly
bounded and converge strongly to $T$ and $T^*$, respectively.
The resolvent identity and contractivity of the inverses give
\[
 \Lambda(W_n)\longrightarrow U=(I+T^*T)^{-1}\quad\text{strongly}.
\]
By \eqref{eq:extraction}, $W_n(g)$ converges strongly to
$W(g)=J_g^*UJ_e$. Thus $\norm{W(g)}\le k_h(g)$ and $W\in\ell^1(G,\BH)$.
Passing to the strong limit in
$J_r^*\Lambda(W_n)J_s=W_n(rs^{-1})$ gives $J_r^*UJ_s=W(rs^{-1})$.
Thus $U=\Lambda(W)$, and faithfulness shows that $W$ inverts $1+X^*X$.

Since this holds for every $X$, Lemma~\ref{lem:invert} gives (ii).

To prove (ii)$\Rightarrow$(i), recall that symmetry passes to closed
$*$-subalgebras containing the identity. For $x$ in the subalgebra, the set of
$z\in\C\setminus[0,\infty)$ for which $(x^*x-z1)^{-1}$ belongs to the
subalgebra is open by the Neumann series, relatively closed by continuity,
and nonempty since it contains all such $z$ with $|z|$ sufficiently
large. By connectedness it is all of $\C\setminus[0,\infty)$.

Given a unital C$^*$-algebra $D$ and $X\in\ell^1(G,D)$, let $D_X$
be the unital C$^*$-subalgebra generated by the coefficients of $X$.
Since $X$ has at most countable support, $D_X$ is separable.
It admits a faithful unital representation on $H$, after amplification
if necessary. By (ii) and the preceding observation, $X^*X$ has
nonnegative spectrum in $\ell^1(G,D_X)$ and hence, by inclusion, in
$\ell^1(G,D)$. For nonunital $D$, apply the argument to $\widetilde D$
and to the closed subalgebra $\C1+\ell^1(G,D)$ of
$\ell^1(G,\widetilde D)$. This proves (i).
\end{proof}

\section{Uniform control of normalized powers}\label{sec:powers}

Fix a nonzero $h\in\ell^1(G)_+$ and set
\[
 R=\norm h_1,\qquad M=1+R^2,\qquad q=\frac{R^2}{M}<1 .
\]
For $F\in\F_{h,n}$, let
\begin{equation}\label{eq:normalize}
 Z_F=1-\frac{1+F^*F}{M}=q\,1-\frac{F^*F}{M},\qquad
 b_m(h)=\sup_{n,F}\norm{Z_F^m}_1 \quad(m\ge0).
\end{equation}
The definitions in \eqref{eq:normalize} make sense without any
symmetry assumption. Since $\norm{\Lambda_n(F)}\le R$, we have
$0\le\Lambda_n(Z_F)\le qI$. Applying \eqref{eq:extraction} and
Lemma~\ref{lem:blocks} to the powers gives
\begin{equation}\label{eq:bm}
 \norm{Z_F^m(g)}\le q^m,\qquad
 b_m(h)=\sum_{g\in G}\sup_{n,F}\norm{Z_F^m(g)} .
\end{equation}
The zero block gives $b_m(h)\ge q^m$, while
$\norm{Z_F}_1\le q+R^2/M=2q$ gives $b_m(h)\le(2q)^m$.
Since $b_{m+j}(h)\le b_m(h)b_j(h)$, the limit
\[
 \beta(h)=\lim_{m\to\infty}b_m(h)^{1/m}
         =\inf_{m\ge1} b_m(h)^{1/m}
\]
exists. For infinite $G$, the constant bound $q^m$ in \eqref{eq:bm} is
not summable over $G$, so it does not directly control $b_m(h)$.

\begin{samepage}
\begin{theorem}[Power criterion]\label{thm:powers}
Assume that $\ell^1(G)$ is symmetric. Each of the following conditions
is equivalent to rigid symmetry of $G$.
\begin{enumerate}
\item[\textup{(i)}] For every $h\ne0$ in $\ell^1(G)_+$, we have $\beta(h)=q$.
\item[\textup{(ii)}] For every $h\ne0$ in $\ell^1(G)_+$, there exists $m\ge1$ such that $b_m(h)<1$.
\end{enumerate}
For $h\ne0$ and any $m$ with $b_m(h)<1$, we have
\begin{equation}\label{eq:neumann}
 C_G(h)\le\frac{\sum_{j=0}^{m-1} b_j(h)}{M(1-b_m(h))}.
\end{equation}
\end{theorem}
\end{samepage}
\begin{proof}
Suppose that $G$ is rigidly symmetric. For each pair $m,k\ge1$,
choose an admissible $F_{m,k}$ such that
$\norm{Z_{F_{m,k}}^m}_1>b_m(h)-1/k$. Let $H$ be the Hilbert direct sum of the block spaces. Since $h$
dominates every block, $X=\bigoplus_{m,k} F_{m,k}$ belongs to
$\mathcal A=\ell^1(G,\BH)$.
Define $Z_X$ by \eqref{eq:normalize} with $X$ in place of $F$.
Then $\norm{Z_X^m}_1=b_m(h)$ for every $m$. Indeed, on each finite
partial sum of blocks the corresponding power has norm at most $b_m(h)$.
The coefficient norms increase to those of the full direct sum, so
monotone convergence gives the upper bound. The blocks chosen for this
$m$ give the reverse inequality.

The symmetry of $\mathcal A$ and the bound $\norm X_1\le R$ give
$\sigma_{\mathcal A}(X^*X)\subseteq[0,R^2]$. By the spectral radius formula,
$\beta(h)=\rad_{\mathcal A}(Z_X)\le q$. The lower bound $b_m(h)\ge q^m$
proves (i), which implies (ii) since $q<1$.
Conversely, if $b_m(h)<1$, the Neumann series for $(1-Z_F^m)^{-1}$ gives
\[
 V_F=\frac1M\left(\sum_{j=0}^{m-1} Z_F^j\right)(1-Z_F^m)^{-1}.
\]
This proves \eqref{eq:neumann}. Since $C_G(0)=1$, condition (ii)
gives (iii) of Theorem~\ref{thm:main}, hence rigid symmetry.
\end{proof}

\smallskip
\noindent\textit{The role of the matrix size.}\enspace
For a fixed $n$, if $A_n$ is symmetric, then
\begin{equation}\label{eq:fixed}
 \lim_{m\to\infty}
 \left(\sup_{F\in\F_{h,n}}\norm{Z_F^m}_1\right)^{1/m}=q .
\end{equation}
Indeed, $\F_{h,n}$ is compact in $A_n$. It is closed, its tails are
bounded by those of $h$, and every finite truncation lies in a product
of compact matrix balls. Given $\rho>q$, each $F$ satisfies
$\norm{Z_F^j}_1<\rho^j$ for some $j\ge1$ by the spectral radius formula
in $A_n$. This inequality persists in a neighborhood of $F$. A finite
subcover supplies finitely many exponents, and a common multiple works
for the entire family by submultiplicativity. Taking $\rho\downarrow q$
and using $F=0$ for the lower bound gives \eqref{eq:fixed}.

The exponent obtained by compactness may depend on $n$. We will obtain
a single exponent for all $n$ by estimating the larger quantities
\begin{equation}\label{eq:Bm}
 B_m(h)=\sum_{g\in G}
   \sup_{\substack{n\ge1\\ F_1,\ldots,F_m\in\F_{h,n}}}
   \norm{(Z_{F_1}\cdots Z_{F_m})(g)},\qquad B_0(h)=1 .
\end{equation}
All factors in each product have the same matrix size. For any discrete
group, taking $F=0$ and then comparing constant tuples with arbitrary
tuples gives $q^m\le b_m(h)\le B_m(h)$. We will prove that
$B_m(h)^{1/m}\to q$ whenever $G$ is FC-hypercentral.

\section{The upper FC-central series and coset estimates}\label{sec:cosets}

\begin{samepage}
For a group $Q$, let $\FC(Q)$ consist of the elements with finite
conjugacy class in $Q$. This is a characteristic subgroup, since the
conjugates of a product are products of conjugates of the factors.
The upper FC-central series of $G$ is defined by
\begin{equation}\label{eq:fc}
 H_0=\{e\},\qquad H_{\alpha+1}/H_\alpha=\FC(G/H_\alpha),\qquad
 H_\lambda=\bigcup_{\alpha<\lambda}H_\alpha
\end{equation}
at successor and limit ordinals, respectively. These subgroups are
normal in $G$. We call $G$ \emph{FC-hypercentral} if $H_\gamma=G$
for some ordinal $\gamma$.
\end{samepage}

A group is ICC if every nonidentity element has infinite conjugacy
class. For the proof of Theorem~\ref{thm:A} we need one direction of
the characterization of FC-hypercentral groups given by Bédos and
Omland \cite[Corollary~2.6]{BO}. We include the short proof.

\begin{lemma}\label{lem:icc}
A discrete group with no nontrivial ICC quotient is FC-hypercentral.
\end{lemma}
\begin{proof}
Choose an ordinal $\kappa$ with $|\kappa|>|G|$. Then
$H_{\alpha+1}=H_\alpha$ for some $\alpha<\kappa$. Otherwise the
pairwise disjoint sets $H_{\alpha+1}\setminus H_\alpha$ would supply
$|\kappa|$ distinct elements of $G$. At this stage,
$\FC(G/H_\alpha)=\{e\}$, so $G/H_\alpha$ is ICC. By hypothesis this
quotient is trivial, and hence $H_\alpha=G$.
\end{proof}

The following estimates hold for every discrete group.
Let $I$ be a nonempty index set. For each $i\in I$ fix a nonzero
Hilbert space $K_i$ and a nonempty subset
$\X_i\subseteq\ell^1(G,\mathcal B(K_i))$. We consider families
$\X=(\X_i)_{i\in I}$ satisfying
\begin{equation}\label{eq:envfamily}
 a_\X(g):=\sup_{i\in I}\sup_{x\in\X_i}\norm{x(g)},\qquad
 \norm{\X}_1:=\sum_{g\in G}a_\X(g)<\infty .
\end{equation}
The set $\supp a_\X$ is at most countable and contains $\supp x$
for every $i\in I$ and every $x\in\X_i$.
For two such families over the same spaces, set
$(\X\Y)_i=\{xy:x\in\X_i,\ y\in\Y_i\}$. Thus a product in
$(\X^m)_i$ has $m$ independently chosen factors in $\X_i$.
We put $(\X^0)_i=\{1\}$. If $\star$ denotes scalar convolution, then
$a_{\X\Y}\le a_\X\star a_\Y$. In particular, every fixed power
satisfies \eqref{eq:envfamily}.

For $S\subseteq G$, let $x|_S=x\one_S$ on $G$ and let $\X|_S$
denote the family of all such restrictions. We use $\Lambda_i$ for
the regular representation on $\ell^2(G)\otimes K_i$, also when a
function is supported in a single coset. For $N\triangleleft G$, define
\begin{equation}\label{eq:pn}
 p_N(\X)=\sum_{c\in G/N}\sup_{i\in I}\sup_{x\in\X_i}
                        \norm{\Lambda_i(x|_c)} .
\end{equation}
The two extreme cases are
\begin{equation}\label{eq:ends}
 p_G(\X)=\sup_{i,x}\norm{\Lambda_i(x)},\qquad
 p_{\{e\}}(\X)=\norm{\X}_1 ,
\end{equation}
since $\norm{\lambda_g\otimes x(g)}=\norm{x(g)}$. Our purpose is to
compare the growth of these two quantities under products.

\begin{lemma}\label{lem:coset}
For $N\triangleleft G$ and $c\in G/N$ we have
\[
 \norm{\Lambda_i(x|_c)}\le\norm{\Lambda_i(x)},\qquad
 p_N(\X\Y)\le p_N(\X)p_N(\Y).
\]
If $N\subseteq L$ are normal in $G$, then $p_L(\X)\le p_N(\X)$.
\end{lemma}
\begin{proof}
Write $P_d$ for the orthogonal projection onto $\ell^2(d)\otimes K_i$
for $d\in G/N$. The matrix entry in row $r$ and column $s$ comes from
the coset $c$ precisely when $(rN)(sN)^{-1}=c$. Hence
\[
 \Lambda_i(x|_c)=\sum_{d\in G/N}P_{cd}\Lambda_i(x)P_d .
\]
The ranges on the right are pairwise orthogonal. For each vector $\xi$,
at most countably many $P_d\xi$ are nonzero and
\[
 \sum_d\norm{P_{cd}\Lambda_i(x)P_d\xi}^2
 \le\norm{\Lambda_i(x)}^2\sum_d\norm{P_d\xi}^2
 =\norm{\Lambda_i(x)}^2\norm{\xi}^2 .
\]
This proves strong convergence of the finite subsums and the norm bound.

By absolute convergence in $\ell^1$,
\[
 (xy)|_c=\sum_{d\in G/N}(x|_d)(y|_{d^{-1}c}).
\]
Apply $\Lambda_i$, bound the two factors by their respective suprema,
and sum over $c$ to obtain submultiplicativity. Finally, decomposing
each $L$-coset into $N$-cosets and applying the triangle inequality
gives the last assertion.
\end{proof}

\begin{lemma}\label{lem:limit}
If $(N_\alpha)$ is an increasing chain of normal subgroups with union
$U$, then $p_{N_\alpha}(\X)\downarrow p_U(\X)$.
\end{lemma}
\begin{proof}
For a finite set $S\fin G$ and every normal subgroup $N$,
\begin{equation}\label{eq:tail}
 \big|p_N(\X)-p_N(\X|_S)\big|\le
 \sum_{g\notin S}a_\X(g)=:\eta_S .
\end{equation}
Indeed, on each coset the absolute difference of the two suprema is at
most the supremum of the norms of the omitted terms on that coset.
Summing yields \eqref{eq:tail}. For $s,t\in S$, every relation
$s^{-1}t\in U$ already holds in some $N_\alpha$. There are only finitely
many pairs, so the partitions of $S$ induced by $N_\alpha$ and $U$
eventually agree. Consequently
$p_{N_\alpha}(\X|_S)=p_U(\X|_S)$ eventually. The total error is at
most $2\eta_S$, which is arbitrarily small for a suitable finite $S$.
Monotonicity follows from Lemma~\ref{lem:coset}.
\end{proof}

\section{Growth of mixed products}\label{sec:rates}

The next estimate compares two successive terms of \eqref{eq:fc}.
We group a finite part of the envelope by cosets and keep each
remaining point separate. This permits a uniform count of the cosets
that can occur in a product, even when its factors vary.

\begin{proposition}\label{prop:step}
Let $N\subseteq L$ be normal subgroups of $G$ with
$L/N\subseteq\FC(G/N)$. For each finite $S\fin G$ there exists a
finite conjugation-invariant set $D\subseteq G/N$ containing the
identity such that, for every family satisfying \eqref{eq:envfamily}
and every $m\ge1$,
\begin{align}
 p_N(\X^m)
 &\le |D^m|\big(p_L(\X|_S)+\eta_S\big)^m \notag\\
 &\le |D^m|\big(p_L(\X)+2\eta_S\big)^m ,
 \label{eq:step}\\
 |D^m|&\le\binom{m+|D|-1}{|D|-1} .\label{eq:poly}
\end{align}
Here $\eta_S$ is as in \eqref{eq:tail}, and $D^m$ is the set of
products of $m$ elements of $D$.
\end{proposition}

\begin{proof}
Write $\bar g=gN$. For each $c\in G/L$ meeting $S$, choose $t_c\in c$.
For $s\in S\cap c$, the element $\overline{s t_c^{-1}}$ lies in $L/N$.
Let $D$ be the union of the identity and all the conjugacy classes in
$G/N$ of these elements. The hypothesis makes $D$ finite. This choice
depends only on $S$, the subgroups and the representatives.

Use the same set of indices for every $x\in\X_i$, namely the disjoint
union of the cosets $c$ meeting $S$ and the points
$g\in\supp a_\X\setminus S$. This index set is at most countable.
For an index of the first kind put $x_c=x|_{S\cap c}$.
For an index of the second kind put $x_g=x|_{\{g\}}$ and $t_g=g$.
For either kind of index $j$, write
$u_j=\sup_{i,x}\norm{\Lambda_i(x_j)}$. Then
\begin{equation}\label{eq:pieces}
 \overline{\supp x_j}\subseteq D\bar t_j,\qquad
 \sum_j u_j=p_L(\X|_S)+\eta_S ,
\end{equation}
where the bar on a set denotes its image in $G/N$. In particular,
each point outside $S$ contributes its own mass $a_\X(g)$.

Fix a word $\mathbf j=(j_1,\ldots,j_m)$ of indices. For any
$x^{(1)},\ldots,x^{(m)}\in\X_i$, the product
$W_{\mathbf j}=x^{(1)}_{j_1}\cdots x^{(m)}_{j_m}$ satisfies
\[
 \overline{\supp W_{\mathbf j}}
 \subseteq \prod_{\ell=1}^m (D\bar t_{j_\ell})
 =D^m\bar t_{j_1}\cdots\bar t_{j_m}=:E_{\mathbf j}.
\]
Indeed, $D$ commutes as a set with each element of $G/N$, including
the representatives of points outside $S$. Thus $E_{\mathbf j}$ is
fixed before we take the supremum over $i$ and over the factors.
By Lemma~\ref{lem:coset}, for every $b\in G/N$,
\[
 \norm{\Lambda_i(W_{\mathbf j}|_b)}
 \le \one_{E_{\mathbf j}}(b)\prod_{\ell=1}^m u_{j_\ell}.
\]

The expansion of $x^{(1)}\cdots x^{(m)}$ into words converges absolutely
in $\ell^1$, since for each factor the pieces have disjoint supports.
Applying the triangle inequality on each coset, then the supremum over
the factors and their common index, gives
\[
 \begin{aligned}
 p_N(\X^m)
 &\le\sum_{b\in G/N}\sum_{\mathbf j}\one_{E_{\mathbf j}}(b)
                     \prod_{\ell=1}^m u_{j_\ell} \\
 &\le |D^m|\sum_{\mathbf j}\prod_{\ell=1}^m u_{j_\ell}
   = |D^m|\Big(\sum_j u_j\Big)^m .
 \end{aligned}
\]
Equations \eqref{eq:pieces} and \eqref{eq:tail} give \eqref{eq:step}.

To prove \eqref{eq:poly}, order the finite set $D$. In a word of
length $m$, replace any adjacent pair $a>b$ by $b,b^{-1}ab$.
Conjugation invariance keeps both letters in $D$. This preserves the
product and strictly decreases the word in lexicographic order. Since
there are only finitely many words of length $m$, the process terminates.
Every product therefore has a nondecreasing representative. Such words
are determined by the multiplicities of the $|D|$ letters, giving
\eqref{eq:poly}.
\end{proof}

\begin{samepage}
\begin{major}\label{thm:B}
Let $G$ be a discrete FC-hypercentral group. Every family
satisfying \eqref{eq:envfamily} has
\begin{equation}\label{eq:rates}
 \lim_{m\to\infty}p_{\{e\}}(\X^m)^{1/m}
   =\lim_{m\to\infty}p_G(\X^m)^{1/m}.
\end{equation}
More precisely, if $p_G(\X^k)<t^k$ for some $k\ge1$ and $t>0$,
then $p_{\{e\}}(\X^m)<t^m$ for some $m\ge1$.
\end{major}
\end{samepage}

\begin{proof}
By Lemma~\ref{lem:coset}, both sequences are submultiplicative, so
the limits of their roots exist and equal the respective infima.
Fix $t$ as in the second assertion. Since $H_\gamma=G$, there is a
least ordinal $\alpha$ for which
\[
                  p_{H_\alpha}(\X^k)<t^k
                  \quad\text{for some }k\ge1 .
\]
Fix such a $k$. If $\alpha$ is a nonzero limit ordinal,
Lemma~\ref{lem:limit} applied to the fixed family $\X^k$ gives the same
strict inequality at an earlier stage. This contradicts minimality.

Suppose $\alpha=\beta+1$. Set $N=H_\beta$, $L=H_\alpha$ and
$\Y=\X^k$. By \eqref{eq:fc} we have $L/N=\FC(G/N)$.
Since $a_\Y$ is summable, we can choose a finite $S$ such that
\[
 b:=p_L(\Y)+2\sum_{g\notin S}a_\Y(g)<t^k .
\]
With this $S$ fixed, Proposition~\ref{prop:step} gives a single $D$
such that
\[
 p_N(\X^{kj})=p_N(\Y^j)\le |D^j| b^j<t^{kj}
\]
for all sufficiently large $j$, since $|D^j|^{1/j}\to1$.
This again contradicts minimality. Thus $\alpha=0$.

Every $t$ greater than the right-hand side of \eqref{eq:rates}
satisfies the hypothesis of the second assertion. Letting $t$ decrease
to that limit proves one inequality. The other follows from
$p_G(\X^m)\le p_{\{e\}}(\X^m)$.
\end{proof}

\section{Uniform inversion and rigid symmetry}\label{sec:conclusion}

We first work under the sole assumption that $G$ is FC-hypercentral.
Theorem~\ref{thm:B} applies to the normalized elements $Z_F$ in
\eqref{eq:normalize} without any prior assumption on the invertibility
of $1+F^*F$ in $A_n$.

\begin{proposition}\label{prop:mixed}
Let $G$ be a discrete FC-hypercentral group. For each
nonzero $h\in\ell^1(G)_+$, the quantities in \eqref{eq:normalize} and
\eqref{eq:Bm} satisfy
\[
 \lim_{m\to\infty}B_m(h)^{1/m}
 =\lim_{m\to\infty}b_m(h)^{1/m}
 =\frac{\norm h_1^2}{1+\norm h_1^2}.
\]
\end{proposition}
\begin{proof}
Take $K_n=\C^n$ and $\X_n=\{Z_F:F\in\F_{h,n}\}$.
By \eqref{eq:normalize},
\[
 a_\X\le q\delta_e+M^{-1}(h^*\star h),\qquad
 0\le\Lambda_n(Z_F)\le qI .
\]
Here $h^*(g)=h(g^{-1})$. The first inequality gives
\eqref{eq:envfamily}. By the second, every product of $m$ factors has
regular norm at most $q^m$. Taking all $F_j=0$ gives equality. Thus
\[
       p_G(\X^m)=q^m,\qquad p_{\{e\}}(\X^m)=B_m(h).
\]
Theorem~\ref{thm:B} gives the limit for $B_m(h)$. The inequalities
$q^m\le b_m(h)\le B_m(h)$ give the other limit.
\end{proof}

\begin{samepage}
\begin{major}\label{thm:C}
Every discrete FC-hypercentral group $G$ is rigidly symmetric. For each
$h\in\ell^1(G)_+$, all the inverses in \eqref{eq:CG} exist and
$C_G(h)=\sum_g k_h(g)<\infty$. If $h\ne0$, there exists $m\ge1$
such that $B_m(h)<1$, and for every such $m$,
\begin{equation}\label{eq:final}
 C_G(h)=\sum_g k_h(g)
   \le \frac1M\sum_{j=0}^\infty B_j(h)
   \le \frac{\sum_{j=0}^{m-1}B_j(h)}{M(1-B_m(h))}.
\end{equation}
\end{major}
\end{samepage}
\begin{proof}
For $h=0$ we have $k_h=\delta_e$ and $C_G(h)=1$. For $h\ne0$,
Proposition~\ref{prop:mixed} gives $B_j(h)^{1/j}\to q<1$.
Hence $\sum_{j\ge0}B_j(h)$ converges and $B_m(h)<1$ for some $m$.
For $F\in\F_{h,n}$ we have $\norm{Z_F^j}_1\le B_j(h)$. Since
$1+F^*F=M(1-Z_F)$, the Neumann series converges absolutely in $A_n$
and gives
\[
 V_F=\frac1M\sum_{j=0}^\infty Z_F^j,\qquad
 k_h(g)\le K_h(g):=\frac1M\sum_{j=0}^\infty a_{\X^j}(g),
\]
where $\X_n=\{Z_F:F\in\F_{h,n}\}$ and $a_{\X^0}=\delta_e$.

Taking $n=1$ and $h=|f|$ gives invertibility of $1+f^*f$ for every
$f\in\ell^1(G)$. Thus $\ell^1(G)$ is symmetric by Lemma~\ref{lem:invert}.
For each nonzero $h$ we have $b_m(h)\le B_m(h)<1$ for some $m$.
Theorem~\ref{thm:powers}(ii) now gives rigid symmetry.

For $h\ne0$, use \eqref{eq:exhaust} and $\norm{a_{\X^j}}_1=B_j(h)$
to obtain $C_G(h)=\sum_g k_h(g)\le\norm{K_h}_1
=M^{-1}\sum_{j\ge0} B_j(h)$. By Lemma~\ref{lem:coset},
$B_{am+r}(h)\le B_m(h)^a B_r(h)$. Whenever $B_m(h)<1$, summing over
$a\ge0$ and $0\le r<m$ gives \eqref{eq:final}.
\end{proof}

Under the hypotheses of Theorem~\ref{thm:C}, the subgroup
$\Gamma_h=\langle\supp h\rangle$ is at most countable even when $G$
is uncountable. Each admissible $F$ is supported in $\Gamma_h$, as is
$V_F$ by the Neumann series for $h\ne0$ and by $V_0=1$ for $h=0$.
Restriction and extension by zero therefore give
\[
   \supp k_h\subseteq\Gamma_h,\qquad
   C_G(h)=C_{\Gamma_h}(h|_{\Gamma_h}).
\]

\begin{proof}[Proof of Theorem~\ref{thm:A}]
Suppose $\ell^1(G)$ is symmetric. For every $N\triangleleft G$,
summation over cosets gives a surjective unital $*$-homomorphism
$\ell^1(G)\to\ell^1(G/N)$. Since spectra decrease under unital
homomorphisms, $\ell^1(G/N)$ is symmetric. By Omland's theorem
\cite[Theorem~1.1]{O}, every ICC quotient of $G$ is therefore trivial.
Lemma~\ref{lem:icc} implies that $G$ is FC-hypercentral.
Both assertions now follow from Theorem~\ref{thm:C}.
\end{proof}

\begin{samepage}
\begin{corollary}[Hypersymmetry]\label{cor:fell}
For any discrete group $G$, symmetry of $\ell^1(G)$, rigid
symmetry of $G$, and symmetry of $\ell^1(G\mid\mathcal D)$ for every
Fell bundle $\mathcal D$ over $G$ are equivalent.
\end{corollary}
\begin{proof}
Theorem~\ref{thm:A} gives the first implication. For the second, apply
\cite[Theorem~2.3(i)]{FJM} to the Banach $*$-algebra of summable
sections of $\mathcal D$. The trivial bundle with fiber $\C$ gives
the remaining implication.
\end{proof}
\end{samepage}

\smallskip
\noindent\textit{Acknowledgments} ChatGPT (OpenAI) was used to assist in the development of proofs and the preparation of the manuscript. All mathematical arguments have been independently verified by the author.

\end{document}